\documentclass[sigconf,nonacm]{acmart}
\usepackage{enumitem}
\usepackage{mathtools}
\usepackage{tikz}
\usetikzlibrary{arrows.meta,calc,decorations.markings}

\AtEndPreamble{\theoremstyle{acmdefinition}\newtheorem{remark}[theorem]{Remark}}

\newcommand{\R}{\mathbb{R}}

\newcommand{\N}{\mathbb{N}}
\newcommand{\cA}{\mathcal{A}}
\newcommand{\norm}[1]{\|#1\|}

\newcommand{\RR}{\mathbb{R}}
\newcommand{\QQ}{\mathbb{Q}}

\begin{document}

\title{Uniform Stability of Continuous-Time Switched Linear Systems Is Undecidable}

\author{Ivan O. Shevchenko}
\email{i3shevch@uwaterloo.ca}
\affiliation{%
  \department{Department of Applied Mathematics}
  \institution{University of Waterloo}
  \city{Waterloo}
  \state{Ontario}
  \country{Canada}}

\author{Jun Liu}
\email{j.liu@uwaterloo.ca}
\affiliation{%
  \department{Department of Applied Mathematics}
  \institution{University of Waterloo}
  \city{Waterloo}
  \state{Ontario}
  \country{Canada}}

\author{Xinzhi Liu}
\email{xzliu@uwaterloo.ca}
\affiliation{%
  \department{Department of Applied Mathematics}
  \institution{University of Waterloo}
  \city{Waterloo}
  \state{Ontario}
  \country{Canada}}

\begin{abstract}
We study whether stability properties of continuous-time switched linear systems determined by matrices with rational entries are decidable, focusing on two such properties: uniform stability, and the property that the largest Lyapunov exponent of the system is nonpositive. We show that both properties are undecidable. More precisely, uniform stability is undecidable for every fixed dimension $n \geq 94$ and every fixed number of subsystems $m \geq 3$, while nonpositivity of the largest Lyapunov exponent is undecidable for every fixed $m \geq 3$ if the dimension is allowed to vary. Both results remain true for the subclass of switched systems whose subsystems are determined by matrices with nonnegative off-diagonal entries. Our results follow from existing undecidability results together with an explicit construction which allows us to pass from a discrete-time switched linear system determined by $m$ matrices in dimension $n$ to a continuous-time switched linear system determined by $m+1$ matrices in dimension $2n$.
\end{abstract}

\begin{CCSXML}
<ccs2012>
<concept>
<concept_id>10003752.10003753.10003754</concept_id>
<concept_desc>Theory of computation~Computability</concept_desc>
<concept_significance>500</concept_significance>
</concept>
<concept>
<concept_id>10010147.10010178.10010213.10010214</concept_id>
<concept_desc>Computing methodologies~Computational control theory</concept_desc>
<concept_significance>300</concept_significance>
</concept>
</ccs2012>
\end{CCSXML}

\ccsdesc[500]{Theory of computation~Computability}
\ccsdesc[300]{Computing methodologies~Computational control theory}

\keywords{switched linear systems, uniform stability, Lyapunov exponent, joint spectral radius, undecidability}

\maketitle

%======================================================================
\section{Introduction}\label{sec:intro}
%======================================================================

Researchers in dynamical systems and control theory have a long tradition of searching for algorithms that decide whether a given system has a certain property. Among the most important such properties are stability properties, which describe the behaviour of the trajectories of a system as time goes to infinity. It is possible, however, for such properties to be \textit{undecidable}, in which case no such general algorithms exist. A class of systems for which this question has received much attention is that of \emph{switched systems}, whose dynamics switch among finitely many individual ``subsystems'' \cite{Lib03}. If the switching is not known in advance (which happens, for example, when switching is caused by unpredictable changes in the operation of the system), then one generally seeks to investigate stability under \emph{arbitrary} switching. Already for discrete-time switched linear systems, whether or not (asymptotic) stability under arbitrary switching is decidable is a well-known open problem~\cite[Problem~10.2]{BTT04}. In this paper, we consider related questions for switched linear systems in continuous time.

A \emph{switched linear system} in continuous time is described by a differential equation
\begin{equation}\label{eq:switched}
\dot x(t)=A_{\sigma(t)}x(t),\qquad x(t)\in\R^n,
\end{equation}
where $A_1,\dots,A_m \in \RR^{n\times n}$ are fixed matrices and the \emph{switching signal} $\sigma:\RR_{\geq0}\to\{1,\dots,m\}$ is a piecewise-constant function which ``selects'' at every point in time which of the \emph{subsystems} $\dot x=A_1x,\dots,\dot x=A_m x$ is currently governing the dynamics.

The stability properties we will primarily discuss in this paper are uniform stability, uniform asymptotic stability, and properties related to Lyapunov exponents. The system~\eqref{eq:switched} is \emph{uniformly stable} if there is a constant $C$ such that $|x(t)|\le C|x(0)|$ for every solution $x(t)$ of~\eqref{eq:switched} and all $t\ge0$, and it is \emph{uniformly asymptotically stable} (UAS) if, in addition, all solutions converge to zero (uniformly with respect to the switching signal). The \emph{largest Lyapunov exponent} $\lambda(A_1,\dots,A_m)$ may be thought of as a maximal ``growth rate'' of solutions of~\eqref{eq:switched}, and the property $\lambda(A_1,\dots,A_m)\le0$ is a weaker notion of stability than both uniform stability and UAS.

We will consider switched linear systems determined by matrices with rational entries, that is, matrices $A_{1}, \ldots, A_{m} \in \QQ^{n \times n}$. The reason we require rational entries is because each such system may then be described by a finite amount of data, namely, the dimension $n$, the number $m$ of subsystems, and the numerator and denominator of every entry of $A_1,\dots,A_m$. This data can then be given as input to an algorithm. A property of these rational-matrix switched linear systems is called \emph{decidable} if there exists an algorithm which, given the data describing an arbitrary such system, halts after finitely many steps and correctly answers whether or not the system has the property. Otherwise, the property is called \emph{undecidable}.

\paragraph{Our work}

In this paper we show that the property of uniform stability for continuous-time switched linear systems is undecidable, and also that it is undecidable whether $\lambda(A_1,\dots,A_m)\le0$. More precisely, in Corollary~\ref{cor:undec} we prove the following:
\begin{itemize}
    \item For any fixed $n \geq 94$ and $m \geq 3$, there is no algorithm whose input is the description of a switched linear system of dimension $n$ and number of subsystems $m$ which determines whether the system is uniformly stable.
    \item For any fixed $m \geq 3$, there is no algorithm whose input is the description of a switched linear system of any dimension $n \geq 1$ and number of subsystems $m$ which determines whether $\lambda(A_{1}, \ldots, A_{m}) \leq 0$.
\end{itemize}
Both of these results are also shown to be true for the subclass of \emph{positive} switched linear systems, whose subsystems are all determined by matrices with nonnegative off-diagonal entries (these are sometimes called \textit{Metzler} matrices).

The proofs of these results both rely on ``transferring'' the undecidability from two analogous problems for \textit{discrete-time} switched linear systems given by $x_{t+1}=M_{\sigma(t)}x_t$, for which these problems are already proven to be undecidable \cite{BT00,BC03}. Namely, these are the problems of deciding whether all products of given matrices $M_1,\dots,M_m$ are bounded, and deciding whether $\varrho(M_1,\dots,M_m)\le1$, where $\varrho(M_1,\dots,M_m)$ is the joint spectral radius (Section~\ref{sec:prelim}). Given matrices $M_1,\dots,M_m\in\R^{n\times n}$, we will provide an explicit way to construct new matrices $T_1,\dots,T_m,S\in\R^{2n\times2n}$ in such a way that makes it easy to pass between the discrete-time switched linear system $x_{t+1}=M_{\sigma(t)}x_t$ and the continuous-time switched linear system with the $m+1$ subsystems $\dot x=T_1x,\dots,\dot x=T_m x$ and $\dot x=Sx$ (Definition~\ref{def:construction}). In particular, our main technical theorem (Theorem~\ref{thm:main}) states that the new continuous-time system is uniformly stable if and only if all products of $M_1,\dots,M_m$ are bounded, and that $\lambda(T_1, \ldots, T_m, S)\le0$ if and only if $\varrho(M_1,\dots,M_m)\le1$.

\paragraph{Relation to the literature}
Undecidability and complexity results are by now relatively common in dynamical systems and control theory; see the survey \cite{BTsurvey}. Results about stability, which concerns all trajectories of a system at once, are typically harder to obtain than results about a single trajectory. For discrete-time switched linear systems, Blondel and Tsitsiklis \cite{BT00} proved that it is undecidable whether all products of a pair of rational matrices $M_1,M_2$ are bounded, and whether $\varrho(M_1,M_2)\le1$. A few years after, Blondel and Canterini \cite[Corollary~2.1]{BC03} showed that such boundedness remains undecidable for pairs of $47\times47$ matrices with nonnegative rational entries; see also \cite[Theorem~2.6]{Jun09}. Undecidability of stability is also known for other classes of hybrid systems, for example piecewise-linear discrete-time systems \cite[Corollary~3]{BT00}, saturated linear systems \cite{BBKT01}, and rectangular hybrid automata \cite{PV13}. For continuous-time switched linear systems, necessary and sufficient conditions for UAS are known for two subsystems in dimension two \cite{Bos02,BBM09}. The closest existing result to undecidability of a stability property in our setting of continuous-time switched linear systems is given by the work of Gurvits and Olshevsky \cite{GO09}, who proved that deciding UAS for such systems is NP-hard. We are not aware of any undecidability results for stability properties of continuous-time switched linear systems under arbitrary switching.

We should note that there are a number of existing ways to pass from discrete-time switched linear systems to continuous-time switched linear systems and back, for example using the various methods outlined in \cite{PJ16, CGPS21, Bla95}, \cite[Lemma~4.26]{BM15}. However, the authors are not aware of any construction in the literature which carries over boundedness of all matrix products of $M_1, \ldots, M_m$, or the condition $\varrho(M_1,\dots,M_m)\le1$, to continuous-time switched linear systems under arbitrary switching.

\paragraph{Organization}
In Section~\ref{sec:prelim} we recall the precise definitions and existing results required in later sections. Section~\ref{sec:construction} contains the main construction and accompanying theorem, and Section~\ref{sec:undec} applies these to obtain the undecidability results. Section~\ref{sec:discussion} explains why our approach does not apply to uniform asymptotic stability, and discusses open problems.

%======================================================================
\section{Preliminaries}\label{sec:prelim}
%======================================================================

Throughout the paper, we denote by $|\cdot|$ the Euclidean norm and by $\norm{\cdot}$ the induced operator norm from $|\cdot|$. For a square matrix $P$, we denote by $\rho(P)$ its spectral radius. For $s\in\R$ we write $s^+=\max\{s,0\}$.

\subsection{Switched linear systems}
Let $A_1,\dots,A_m \in \RR^{n \times n}$ and fix $a=\max_{1\leq i\leq m}\norm{A_i}$. A \emph{switching signal} is a piecewise-constant function $\sigma:\RR_{\geq0}\to\{1,\dots,m\}$ with finitely many discontinuities on every bounded interval, and is (by convention) taken to be continuous from the right \cite[Section~1.1.2]{Lib03}. Letting $0=t_0<t_1<t_2<\dots$ be the discontinuities of $\sigma$ (together with $0$) and denoting $\sigma(t)=i_j$ for $t \in [t_{j-1},t_j)$, the solutions of the switched system~\eqref{eq:switched} may be written as $x(t)=\Phi_\sigma(t)x(0)$ where the \textit{state transition matrix} $\Phi_{\sigma}(t)$ is a product of matrix exponentials:
\[
\Phi_\sigma(t)=e^{(t-t_{q-1})A_{i_q}}e^{(t_{q-1}-t_{q-2})A_{i_{q-1}}}\cdots e^{t_1A_{i_1}}, \hspace{20px} t_{q-1}\le t<t_q.
\]
Every matrix exponential in this product may be written as $e^{\tau_jA_{i_j}}$ for some $\tau_{j}\ge0$, where we have $\sum_j\tau_j=t$. For $s\ge0$, the \textit{shifted switching signal} $\sigma(\cdot+s)$ is given by $t\mapsto\sigma(t+s)$; it is also a switching signal, and it satisfies
\begin{equation}\label{eq:cocycle}
\Phi_\sigma(t+s)=\Phi_{\sigma(\cdot+s)}(t)\,\Phi_\sigma(s), \hspace{20px} s,t\ge0.
\end{equation}
Now, denote
\[
g_{A_1,\dots,A_m}(t)=\sup_\sigma\norm{\Phi_\sigma(t)},
\]
where the supremum is over all possible switching signals $\sigma: \RR_{\geq0} \to \{1, \ldots, m\}$. Then for $t \geq 0$ we have $e^{-at}\le g_{A_1,\dots,A_m}(t)\le e^{at}$,  and by~\eqref{eq:cocycle} we also have the ``submultiplicativity'' condition
\begin{equation}\label{eq:submult_of_g}
    g_{A_1,\dots,A_m}(t+s)\le g_{A_1,\dots,A_m}(t)\,g_{A_1,\dots,A_m}(s)
\end{equation}
where $t,s \geq 0$. The switched linear system~\eqref{eq:switched} is said to be \textit{uniformly stable} if $\sup_{t\ge0}g_{A_1,\dots,A_m}(t)<\infty$, and is said to be \textit{uniformly asymptotically stable} (UAS) if there is a class-$\mathcal{KL}$ function $\beta: \RR_{\geq0} \times \RR_{\geq0} \to \RR_{\geq0}$ such that, for all possible solutions $x(t)$ of \eqref{eq:switched} and all $t \geq 0$, we have 
\begin{equation*}
    |x(t)|\le\beta(|x(0)|,t);
\end{equation*}
see \cite[Section~2.1.1]{Lib03}. The \textit{largest Lyapunov exponent} \cite[(2.28)]{SG11} of the switched linear system~\eqref{eq:switched} is the quantity
\[
\lambda(A_1,\dots,A_m)=\limsup_{t\to\infty}\frac1t\log g_{A_1,\dots,A_m}(t)\in[-a,a].
\]
Uniform stability as we have defined it above is the specialization to switched linear systems of the more general definition of uniform stability given in \cite[Definition~2.1(4)]{SG11}. Our definition may be interpreted as saying that the set of states reachable at any time $t \geq 0$ by the switched system, starting from the unit sphere, is bounded. The following lemma relates the largest Lyapunov exponent of a switched linear system with the properties of UAS and uniform stability.

\begin{lemma}\label{lem:uas}
The switched linear system~\eqref{eq:switched} is UAS if and only if $\lambda(A_1,\dots,A_m)<0$. Furthermore, if the switched system is uniformly stable then we have $\lambda(A_1,\dots,A_m)\le0$.
\end{lemma}
\begin{proof}
Suppose first that the switched system is UAS. Taking the class-$\mathcal{KL}$ function $\beta$ from the UAS definition, we may choose $T>0$ with $\beta(1, T) \leq \frac{1}{2}$. Then $g_{A_1,\dots,A_m}(T)\le\frac12$, and by \eqref{eq:submult_of_g} we also have
\begin{equation*}
    g_{A_1,\dots,A_m}(t)\le e^{aT}2^{-\lfloor t/T\rfloor},
\end{equation*}
so that $\lambda(A_1,\dots,A_m)\le-(\log2)/T<0$. Conversely, suppose $\lambda(A_1,\dots,A_m)<0$, so that $\lambda(A_1,\dots,A_m) < \gamma$ for some $\gamma<0$. By the definition of $\limsup$ there exists a time $t_*>0$ such that for all $t \geq t_{*}$, $\frac{1}{t}\log g_{A_1, \ldots, A_m}(t) < \gamma$. Set $C=e^{(a-\gamma)t_*}$, and note that $C\geq 1$ since $a-\gamma > 0$. Thus, for $t \geq t_*$ we have
\begin{equation*}
    g_{A_1,\dots,A_m}(t)\le e^{\gamma t} \leq Ce^{\gamma t}.
\end{equation*}
Furthermore, for $t\le t_*$ we have
\begin{equation*}
    g_{A_1,\dots,A_m}(t)\le e^{at}\le e^{at_*}=e^{(a-\gamma)t_*}e^{\gamma t_*}\le Ce^{\gamma t}.
\end{equation*}
Hence $|x(t)|\le Ce^{\gamma t}|x(0)|$ for all $t \geq 0$, so the system is UAS with $\beta(r,t)=Cre^{\gamma t}$. The second assertion, that uniform stability implies $\lambda(A_1, \ldots, A_m) \leq 0$, follows directly from the definitions.
\end{proof}

\subsection{Products of matrices}
Let $M_1,\dots,M_m$ be real $n\times n$ matrices. We will index products of these matrices by \textit{words} over the set $\{1,\dots,m\}$. Informally, such a word is a finite string $v=i_1i_2\cdots i_k$ of symbols $i_1,\dots,i_k\in\{1,\dots,m\}$. The \emph{length} of a word $v=i_1i_2\cdots i_k$ is the number $|v|=k$ of symbols. There exists a single word of length zero, which we will call the \textit{empty word}. To each word $v=i_1i_2\cdots i_k$ over $\{1,\dots,m\}$ with $|v| \geq 1$, we associate the product $M_v=M_{i_k}\cdots M_{i_1}$; for the empty word $v$, we set $M_v=I$.

We will now define the \emph{joint spectral radius} of the set of matrices $M_1,\dots,M_m$, which is a measure of the fastest possible growth of $M_v$ as the length of $v$ increases (contrast this with $\lambda$, which measures the fastest possible growth of $\Phi_\sigma(t)$ as $t \to \infty$). Precisely, the joint spectral radius $\varrho$ is defined as
\[
\varrho(M_1,\dots,M_m)=\lim_{k\to\infty}\max_{|v|=k}\norm{M_v}^{1/k},
\]
where the maximum is over the finitely many words $v$ of length~$k$ \cite[Definition~1.1 and Lemma~1.2]{Jun09}. Our main technical work in Sections~\ref{sec:construction} and~\ref{sec:undec} will make use of the following foundational results. The first of these results gives a special norm adapted to the matrices $M_1,\dots,M_m$, whose properties will allow us to bound from above the growth of the continuous-time switched systems in Section~\ref{sec:construction}.

\begin{theorem}[{\cite{RS60}, \cite[Proposition~1.4]{Jun09}}]\label{thm:extremal}
For every number $r>\varrho(M_1,\dots,M_m)$, there exists a norm $\norm{\cdot}_*$ on $\R^n$ such that
\begin{equation}\label{eq:norm_*_ineq}
    \norm{M_iy}_*\le r\norm{y}_* \ \ \ \ \text{for all} \ \ \ \ i\in\{1,\dots,m\}, \ y \in \RR^n.
\end{equation}
If we have that the set of all products $M_v$ is bounded (for example, in the operator norm $\norm{\cdot}$) then $\varrho(M_1, \ldots, M_m) \le 1$, and there exists a norm $\norm{\cdot}_*$ satisfying \eqref{eq:norm_*_ineq} with $r=1$; one such norm is given by $\norm{y}_*=\sup_v|M_vy|$ for all $y \in \RR^n$, where the supremum is over all words $v$ (including the empty word), as in the proof of \cite[Proposition~1.4]{Jun09}.
\end{theorem}

The second result, which we will use in the proof of Theorem~\ref{thm:main} to bound from below the growth of the same continuous-time switched systems, shows that the joint spectral radius is related to the (ordinary) spectral radii of the matrix products $M_v$.

\begin{theorem}[{\cite{BW92}, \cite[Theorem~2.3]{Jun09}}]\label{thm:BW}
The joint spectral radius satisfies
\[
\varrho(M_1,\dots,M_m)=\limsup_{k\to\infty}\max_{|v|=k}\rho(M_v)^{1/k}.
\]
In particular, if $\varrho(M_1,\dots,M_m)>1$, then there exists a word $v$ for which $\rho(M_v)>1$.
\end{theorem}

Finally, the following results for discrete-time switched linear systems are the ``source'' of all the undecidability results in this paper. In Section~\ref{sec:undec}, we will transfer them to the continuous-time setting.

\begin{theorem}[{\cite{BC03}, \cite{BT00}}]\label{thm:discrete}
\leavevmode
\begin{enumerate}[label=(\alph*),leftmargin=*,beginpenalty=10000]
\item It is undecidable whether all products of two given $47\times47$ matrices $M_1,M_2$ with nonnegative rational entries are bounded \cite[Corollary~2.1]{BC03}.
\item It is undecidable whether $\varrho(M_1,M_2)\le1$ for two given matrices $M_1,M_2$ of arbitrary size with nonnegative rational entries \cite[Theorem~2]{BT00}.
\end{enumerate}
\end{theorem}
Part~(b) is not stated in this form in \cite{BT00}, but it follows from the proofs there. More precisely, in the paper \cite{BT00}, Theorem~2 (which is stated for matrices with rational entries) is deduced from Theorem~1, whose proof describes an algorithm that transfers undecidability from a known problem (the ``emptiness problem'' for probabilistic finite automata) to the property that two matrices $M_1,M_2$ with rational entries satisfy $\varrho(M_1,M_2)\le1$. The matrices $M_1,M_2$ produced by this algorithm always have nonnegative entries, since one of them is block diagonal with blocks having all nonnegative entries and the other is a permutation matrix. The undecidability of $\varrho\le1$ for matrices with nonnegative rational entries is also stated explicitly in \cite[Theorem~2.6]{Jun09}, but for finitely many matrices instead of exactly two. We cannot use this result, however, because we need exactly two matrices to obtain the lower bound of $m=3$ subsystems in Corollary~\ref{cor:undec}(ii).

%======================================================================
\section{The construction}\label{sec:construction}
%======================================================================

\begin{definition}\label{def:construction}
Let $M_1,\dots,M_m\in\R^{n\times n}$. Write $\R^{2n}=\R^n\times\R^n$, so that each $x \in \RR^{2n}$ may be written as $x=(x_A,x_B)$ with $x_A, x_B \in \RR^n$, and define matrices $T_{1}, \ldots, T_{m}, S$ of size $2n\times2n$ by
\[
T_i=\begin{pmatrix}-I_{n}&0\\ M_i&0\end{pmatrix},\quad 1\le i\le m,\qquad S=\begin{pmatrix}0&I_{n}\\0&-I_{n}\end{pmatrix}.
\]
We denote by $\cA(M_1,\dots,M_m)$ the switched linear system on $\R^{2n}$ with the $m+1$ subsystems $\dot x=T_1x,\dots,\dot x=T_m x$ and $\dot x=Sx$, and we write $g_{\cA(M_1,\dots,M_m)}=g_{T_1,\dots,T_m,S}$ and $\lambda(\cA(M_1,\dots,M_m))=\lambda(T_1,\dots,T_m,S)$.
\end{definition}

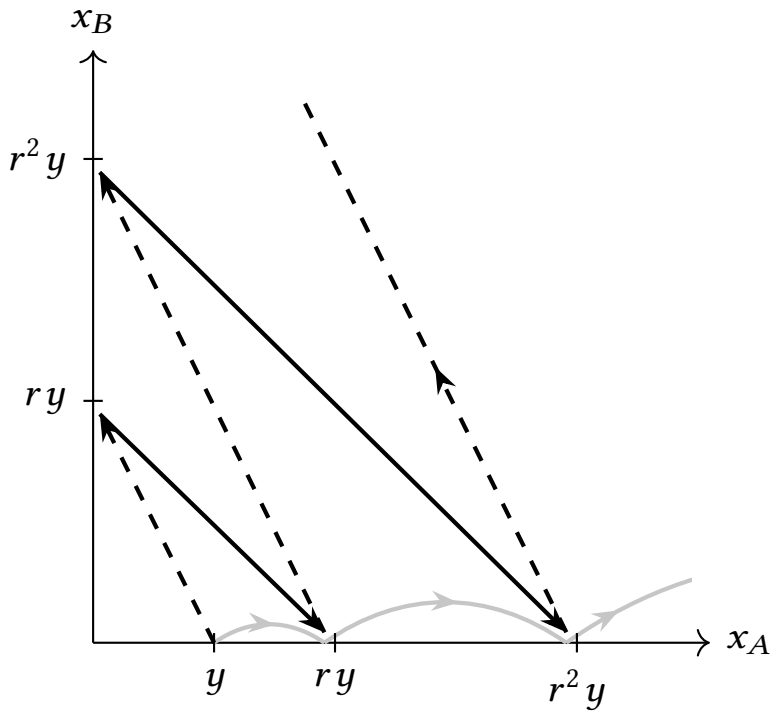
\begin{figure}[t]
\centering
\begin{tikzpicture}[scale=0.8,font=\footnotesize,
  seg/.style={thick, -{Stealth[length=5pt]}},
  midarrow/.style={postaction={decorate},decoration={markings,mark=at position #1 with {\arrow{Stealth[length=5pt]}}}},
  jump/.style={gray!45, thick}]
  % axes
  \draw[->] (0,0) -- (5.1,0) node[right] {$x_A$};
  \draw[->] (0,0) -- (0,4.9) node[above] {$x_B$};
  % Black segments: solutions of x' = T_1 x (dashed; r x_A + x_B is constant, here r = 2)
  % and of x' = S x (solid; x_A + x_B is constant). Each segment stops 3.5pt short of its
  % limit point (reached only as t -> infinity), and the next segment starts exactly where
  % the previous arrowhead ends.
  \coordinate (E0) at (1,0);
  \coordinate (E1) at ($(0,2)!3.5pt!(E0)$);
  \coordinate (E2) at ($(2,0)!3.5pt!(E1)$);
  \coordinate (E3) at ($(0,4)!3.5pt!(E2)$);
  \coordinate (E4) at ($(4,0)!3.5pt!(E3)$);
  % Grey arcs: net effect of running x' = T_1 x and then x' = S x for a long time; each arc
  % ends at the projection onto the x_A-axis of the point where the solid arrow stops.
  \draw[jump, midarrow=0.55] (E0) to[bend left=35] (E2 |- E0);
  \draw[jump, midarrow=0.55] (E2 |- E0) to[bend left=35] (E4 |- E0);
  \begin{scope}
    \clip (3.7,-0.1) rectangle (4.95,1.5);
    \draw[jump, midarrow=0.12] (E4 |- E0) to[bend left=35] ++(4,0);
  \end{scope}
  \draw[seg, dashed] (E0) -- (E1);
  \draw[seg] (E1) -- (E2);
  \draw[seg, dashed] (E2) -- (E3);
  \draw[seg] (E3) -- (E4);
  \draw[thick, dashed, midarrow=0.5] (E4) -- ($(E4)!0.555!(0,8)$);
  % tick labels
  \foreach \x/\l in {1/y, 2/ry, 4/r^2y} \draw (\x,0.08) -- (\x,-0.08) node[below] {$\l$};
  \foreach \y/\l in {2/ry, 4/r^2y} \draw (0.08,\y) -- (-0.08,\y) node[left] {$\l$};
\end{tikzpicture}
\caption{The switched system $\cA(M_1)$ for $n=m=1$ and $M_1=r=2$. The dashed lines are solutions of $\dot x=T_1x$, along which $rx_A+x_B$ is constant. The solid black lines are solutions of $\dot x=Sx$, along which $x_A+x_B$ is constant. Running $\dot x=T_1x$ and then $\dot x=Sx$, each for a long time, sends $(y,0)$ approximately (but not exactly) to $(ry,0)$; this is represented by the grey arrows.}
\Description{Coordinate plane with horizontal axis x_A and vertical axis x_B. A dashed black segment goes from (y,0) on the horizontal axis to (0,2y) on the vertical axis, and a solid black segment goes from (0,2y) back down to (2y,0). A second dashed segment goes from (2y,0) to (0,4y), and a second solid segment goes from (0,4y) to (4y,0). A third dashed segment starts at (4y,0) and heads towards (0,8y), leaving the picture. Arrowheads at the ends of the black segments indicate the direction of motion and stop just short of the endpoints; each segment starts where the previous arrowhead ends. Just above the horizontal axis, curved light-grey arcs with arrowheads in their middles go from y to just before 2y and from there to just before 4y, ending below the points where the solid segments stop; a third arc starts just before 4y and leaves the picture to the right.}
\label{fig:phase}
\end{figure}

When the subsystem $\dot x=T_ix$ is active for all times $t\ge0$, a solution $x(t) = (x_{A}(t), x_{B}(t))$ satisfies $x_{A}(t) \to 0$ and $x_{B}(t) \to x_{B}(0) + M_{i}x_{A}(0)$ as $t\to\infty$. When the subsystem $\dot x=Sx$ is active for all times $t\ge0$, we have $x_{B}(t) \to 0$ and $x_{A}(t) \to x_{A}(0) + x_{B}(0)$ as $t\to\infty$. Explicitly, it is straightforward to compute for $\tau \geq 0$ that
\begin{equation}\label{eq:exp}
e^{\tau T_i}=\begin{pmatrix}e^{-\tau}I&0\\(1-e^{-\tau})M_i&I\end{pmatrix},\qquad e^{\tau S}=\begin{pmatrix}I&(1-e^{-\tau})I\\0&e^{-\tau}I\end{pmatrix}.
\end{equation}
Intuitively speaking, this means that if we run the subsystem $\dot x=T_ix$ for a long time and then run the subsystem $\dot x=Sx$ for a long time, then this sends $(y,0) \in \RR^{2n}$ approximately to $(M_i y,0) \in \RR^{2n}$. This is precisely one time step $y\mapsto M_iy$ of the discrete-time system described by the matrices $M_1, \ldots, M_m$ (see Figure~\ref{fig:phase} for the case $n=m=1$). Note that if all these matrices $M_i$ have nonnegative entries, then all off-diagonal entries of $T_1,\dots,T_m$ and $S$ are nonnegative.

The next lemma shows that, no matter how the subsystems are switched, the trajectories of the switched system $\cA(M_1,\dots,M_m)$ cannot grow much faster than those of the corresponding discrete-time switched system. More precisely, we show that if each $M_i$ ``enlarges'' vectors by at most a factor of $r$ in some norm, then all solutions of $\cA(M_1,\dots,M_m)$ grow at most like $e^{(r-1)^+t}$.

\begin{lemma}\label{lem:norm}
Let $M_1,\dots,M_m\in\R^{n\times n}$, let $\norm{\cdot}_*$ be any norm on $\RR^n$, and let $r \geq 0$ be such that $\norm{M_iy}_*\le r\norm{y}_*$ for all $i \in \{1, \ldots, m\}$ and $y \in \RR^{n}$. Set $N(x) = \norm{x_A}_* + \norm{x_B}_*$ for $x = (x_A, x_B) \in \RR^{2n}$, and denote by $\Phi_{\sigma}(t)$ the state transition matrix corresponding to the switched system $\cA(M_1,\dots,M_m)$. Then for every possible switching signal $\sigma$, every $t \geq 0$, and every $x\in\R^{2n}$, we have
\begin{equation}\label{eq:N_Phi_inequality}
    N(\Phi_\sigma(t)x)\le e^{(r-1)^+t}N(x).
\end{equation}
\end{lemma}
\begin{proof}
Since $\Phi_\sigma(t)$ is a product of matrices of the form $e^{\tau T_i}$ and $e^{\tau S}$ with total duration $t$, it suffices to prove \eqref{eq:N_Phi_inequality} for $\Phi_{\sigma}(t)$ being equal to these matrices (this corresponds to having a constant switching signal $\sigma$); indeed, we may then apply \eqref{eq:N_Phi_inequality} repeatedly to each interval of time on which an arbitrary switching signal $\sigma$ is constant to get the inequality in the general case. Let $\tau\ge0$, and set $\theta(\tau)=1-e^{-\tau} \in [0,1]$. Then by~\eqref{eq:exp}, the assumption $\norm{M_iy}_*\le r\norm{y}_*$, and the fact that $\theta(\tau) \leq \tau$ for all $\tau \geq 0$, we have
\begin{align*}
    N(e^{\tau T_i}x) &= \norm{e^{-\tau}x_{A}}_{*} + \norm{(1-e^{-\tau})M_i x_A + x_B}_{*} \\
    &\leq (1-\theta(\tau))\norm{x_A}_{*} + r\theta(\tau)\norm{x_A}_{*} + \norm{x_B}_{*} \\
    &= (1+(r-1)\theta(\tau)) \norm{x_A}_{*} + \norm{x_B}_{*} \\
    &\leq (1+(r-1)^{+} \tau) \norm{x_A}_{*} + (1+(r-1)^{+}\tau) \norm{x_B}_{*} \\
    &= (1+(r-1)^{+} \tau) N(x),
\end{align*}
and $1+(r-1)^+\tau\le e^{(r-1)^+\tau}$. Similarly,
\begin{align*}
    N(e^{\tau S}x) &= \norm{x_A + (1-e^{-\tau})x_B}_{*} + \norm{e^{-\tau}x_B}_{*} \\
    &\leq \norm{x_A}_{*} + (1-e^{-\tau} + e^{-\tau}) \norm{x_B}_{*} = N(x). \qedhere
\end{align*}
\end{proof}

We state here some useful immediate consequences of Lemma~\ref{lem:norm} and of the explicit formulas~\eqref{eq:exp} (namely, these are equations~\eqref{eq:g_upper} and~\eqref{eq:Pi_limit} below, which will be used in the proof of Theorem \ref{thm:main}).

First, let $\norm{\cdot}_*$ be any norm on $\RR^n$, and let $r \geq 0$ and $N$ be as in Lemma~\ref{lem:norm}. Since all norms on $\R^{2n}$ are equivalent, there are constants $c_1,c_2>0$ with $c_1|x|\le N(x)\le c_2|x|$ for all $x\in\R^{2n}$. Together with the inequality~\eqref{eq:N_Phi_inequality} which we obtain from Lemma~\ref{lem:norm}, this gives
\begin{equation*}
    |\Phi_\sigma(t)x|\le c_1^{-1}N(\Phi_\sigma(t)x)\le (c_2/c_1)e^{(r-1)^+t}|x|
\end{equation*}
for every switching signal $\sigma$, every $t\ge0$, and every $x\in\R^{2n}$. This immediately implies
\begin{equation}\label{eq:g_upper}
g_{\cA(M_1,\dots,M_m)}(t)\le \frac{c_2}{c_1}\,e^{(r-1)^+t}, \hspace{20px} t\ge0.
\end{equation}

Now, fix $\tau>0$ and a word $v=i_1\cdots i_k$ over $\{1, \ldots, m\}$, where $k \geq 1$. Let $\sigma_\tau$ be the $2k\tau$-periodic switching signal that activates the subsystem $\dot x=T_{i_q}x$ on $[(2q-2)\tau,(2q-1)\tau)$ and the subsystem $\dot x=Sx$ on $[(2q-1)\tau,2q\tau)$, for $q=1,\dots,k$. Over one period, the state transition matrix of the switched system with this periodic switching signal $\sigma_{\tau}$ is
\[
\Pi_\tau := \Phi_{\sigma_\tau}(2k\tau) = e^{\tau S}e^{\tau T_{i_k}}\cdots e^{\tau S}e^{\tau T_{i_1}} \in \RR^{2n \times 2n}.
\]
By~\eqref{eq:exp}, as $\tau\to\infty$, for each $i \in \{1, \ldots, m\}$ we have
\[
e^{\tau S}e^{\tau T_i}\to\begin{pmatrix}I&I\\0&0\end{pmatrix}\begin{pmatrix}0&0\\M_i&I\end{pmatrix}=\begin{pmatrix}M_i&I\\0&0\end{pmatrix},
\]
and therefore
\begin{equation}\label{eq:Pi_limit}
\lim_{\tau\to\infty}\Pi_\tau=\Pi_\infty:=\begin{pmatrix}M_v& (M_{i_k}\cdots M_{i_2}) \\0&0\end{pmatrix} \in \RR^{2n \times 2n},
\end{equation}
where the upper right block $M_{i_k}\cdots M_{i_2}$ is the identity matrix if $k=1$.
Since $M_v$ is the upper left block of $\Pi_\infty$, we have $\norm{\Pi_\infty}\ge\norm{M_v}$ (note that the two operator norms $\norm{\cdot}$ here are in different dimensions), and since $\Pi_\infty$ is block triangular we have $\rho(\Pi_\infty)=\rho(M_v)$.

Combining the work above with the ``long-run'' idea described under \eqref{eq:exp}, we now show that the continuous-time switched system $\cA(M_1,\dots,M_m)$ has each of our two stability properties exactly when the discrete-time switched system determined by $M_1,\dots,M_m$ has the corresponding property.

\begin{theorem}\label{thm:main}
Let $M_1,\dots,M_m \in \RR^{n \times n}$.
\begin{enumerate}[label=(\roman*),leftmargin=*]
\item The switched system $\cA(M_1,\dots,M_m)$ is uniformly stable if and only if the set of all products $M_v$ of $M_1,\dots,M_m$ is bounded.
\item We have $\lambda(\cA(M_1,\dots,M_m))\ge0$, with equality holding if $\varrho(M_1,\dots,M_m)\le1$. In the case that $\varrho(M_1,\dots,M_m)>1$,
\begin{equation}\label{eq:lambda_bounds}
    0 < \lambda(\cA(M_1,\dots,M_m)) \leq \varrho(M_1,\dots,M_m)-1.
\end{equation}
In particular, we have that $\cA(M_1,\dots,M_m)$ is never UAS, and furthermore $\lambda(\cA(M_1,\dots,M_m))\le0$ holds if and only if $\varrho(M_1,\dots,M_m)\le1$.
\end{enumerate}
\end{theorem}

\begin{proof}[Proof of Theorem~\ref{thm:main}\textnormal{(i)}]
Suppose first that the set of all products $M_v$ is bounded. By Theorem~\ref{thm:extremal}, there is a norm $\norm{\cdot}_*$ on $\R^n$ such that $\norm{M_iy}_*\le\norm{y}_*$ for all $i \in \{1, \ldots, m\}$ and $y \in \RR^{n}$. Applying~\eqref{eq:g_upper} with this norm and $r=1$ gives $g_{\cA(M_1,\dots,M_m)}(t)\le c_2/c_1$ for all $t\ge0$, thus $\cA(M_1,\dots,M_m)$ is uniformly stable.

Conversely, suppose that the set of all products $M_v$ is unbounded, and let $C\ge1$ be arbitrary. Choose a word $v=i_1\cdots i_k$ with $\norm{M_v}>C$. Since $\norm{I}=1$, $v$ is not the empty word, so $k\ge1$. Recall now the matrix $\Pi_{\infty}$ from~\eqref{eq:Pi_limit}, with the property that $\norm{\Pi_\infty}\ge\norm{M_v}>C$. By this inequality and the definition of $\Pi_{\infty}$, there exists some $\tau>0$ with $\norm{\Pi_\tau}>C$, and hence
\begin{equation*}
    g_{\cA(M_1,\dots,M_m)}(2k\tau)\ge\norm{\Phi_{\sigma_\tau}(2k\tau)}=\norm{\Pi_\tau}>C.
\end{equation*}
Since $C\ge1$ was arbitrary, $\sup_{t\ge0}g_{\cA(M_1,\dots,M_m)}(t)=\infty$, and so $\cA(M_1,\dots,M_m)$ is not uniformly stable.
\end{proof}

\begin{proof}[Proof of Theorem~\ref{thm:main}\textnormal{(ii)}]
We split up this proof into four parts.

\emph{Part 1.} We first show $\lambda(\cA(M_1,\dots,M_m))\ge0$. Under the constant switching signal for which the subsystem $\dot x=T_1x$ is always active, every vector $(0,y) \in \RR^{2n}$ with $y\in\R^n$ is an equilibrium point for the system since $T_1(0,y)=0$. It follows that $g_{\cA(M_1,\dots,M_m)}(t)\ge1$ for all $t\ge0$, hence $\lambda(\cA(M_1,\dots,M_m))\ge0$.

\emph{Part 2.} Next, to simultaneously prove that $\lambda(\cA(M_1, \ldots, M_m)) = 0$ under the assumption $\varrho(M_1, \ldots, M_m) \leq 1$ and also prove the right-hand inequality in \eqref{eq:lambda_bounds} under the assumption $\varrho(M_1, \ldots, M_m) > 1$, it suffices, together with Part~1, to show (with no assumption on $\varrho(M_1,\dots,M_m)$) that
\begin{equation}\label{eq:lambda_cA_rho_+}
    \lambda(\cA(M_1,\dots,M_m))\le(\varrho(M_1,\dots,M_m)-1)^+.
\end{equation}
To begin, let $r>\varrho(M_1,\dots,M_m)$. By Theorem~\ref{thm:extremal}, there exists a norm $\norm{\cdot}_*$ on $\R^n$ such that $\norm{M_iy}_*\le r\norm{y}_*$ for all $i \in \{1, \ldots, m\}$ and $y \in \RR^{n}$. Thus~\eqref{eq:g_upper} holds, and so we have
\[
\lambda(\cA(M_1,\dots,M_m))\le\limsup_{t\to\infty}\frac1t\Big(\log\frac{c_2}{c_1}+(r-1)^+t\Big)=(r-1)^+.
\]
Taking the limit as $r \searrow \varrho(M_1,\dots,M_m)$, we arrive at \eqref{eq:lambda_cA_rho_+}.

\emph{Part 3.} Now, assuming that $\varrho(M_1,\dots,M_m)>1$, we will prove the left-hand inequality in~\eqref{eq:lambda_bounds}. By Theorem~\ref{thm:BW}, there exists a word $v=i_1\cdots i_k$ with $\rho(M_v)>1$. Since $\rho(I)=1$, we must have $k\ge1$. Again recalling the matrix $\Pi_{\infty}$ from \eqref{eq:Pi_limit}, since $\rho(\Pi_\infty)=\rho(M_v)>1$ and the eigenvalues of a matrix depend continuously on its entries \cite[Theorem~2.4.9.2]{HJ13}, from the definition \eqref{eq:Pi_limit} we get some $\tau>0$ with $\rho(\Pi_\tau)>1$. Since the switching signal $\sigma_\tau$ is $2k\tau$-periodic, \eqref{eq:cocycle} gives $\Phi_{\sigma_\tau}(2k\tau j)=\Pi_\tau^j$ for all $j\in\N$, and from \cite[Theorem~5.6.9(a)]{HJ13} we have $\norm{\Pi_\tau^j}\ge\rho(\Pi_\tau^j)=\rho(\Pi_\tau)^j$. From this inequality and the definition of $\lambda$, we thus get
\begin{align*}
    \lambda(\cA(M_1,\dots,M_m)) &\geq \limsup_{t \to \infty} \frac{1}{t} \log \norm{\Phi_{\sigma_{\tau}}(t)} \\
    &\geq \limsup_{j\to\infty}\frac{\log\norm{\Pi_\tau^j}}{2k\tau j}\ge\frac{\log\rho(\Pi_\tau)}{2k\tau}>0.
\end{align*}

\emph{Part 4.} The statement that the switched system $\cA(M_{1}, \ldots, M_{m})$ is never UAS follows immediately from Part~1 and Lemma~\ref{lem:uas}, so it only remains to show that $\lambda(\cA(M_1,\dots,M_m))\le0$ holds if and only if $\varrho(M_1,\dots,M_m)\le1$. But this is already proven in the previous parts: by Part~2, $\varrho(M_1,\dots,M_m)\le1$ implies $\lambda(\cA(M_1,\dots,M_m))=0$, and by Part~3, $\varrho(M_1,\dots,M_m)>1$ implies $\lambda(\cA(M_1,\dots,M_m))>0$. This completes the proof.
\end{proof}

\begin{remark}
The proof of Theorem~\ref{thm:main}\textnormal{(ii)} shows that if $\varrho(M_1,\dots,M_m)>1$, then exponential growth of trajectories of the switched system $\cA(M_1, \ldots, M_m)$ may in fact be achieved by a \textit{periodic} switching signal (namely, $\sigma_{\tau}$ for large enough $\tau > 0$).
\end{remark}

%======================================================================
\section{Undecidability}\label{sec:undec}
%======================================================================

Just like how we explained in Section \ref{sec:intro} that switched systems determined by rational matrices may be described by a finite amount of data, we may also describe any set of matrices $M_1,\dots,M_m$ with rational entries by a finite amount of data: the size $n$, the number $m$, and the numerator and denominator of every entry. Assuming $M_1, \ldots, M_m \in \QQ^{n \times n}$, the matrices $T_1,\dots,T_m,S$ of Definition~\ref{def:construction} which describe the system $\cA(M_1,\dots,M_m)$ also have rational entries: each of these entries is either an entry of one of $M_1,\dots,M_m$ or one of the numbers $0$, $1$, $-1$, at positions that depend only on $n$ and $m$. Hence there exists a simple algorithm which, given the data describing $M_1,\dots,M_m$, writes down the data describing $\cA(M_1,\dots,M_m)$; call this algorithm ``\texttt{Transfer}''.

Suppose now that there is some algorithm ``\texttt{UnifStable}'' which could decide whether a given switched linear system~\eqref{eq:switched} is uniformly stable. Then the (new) algorithm which, given $M_1,\dots,M_m$, first writes down $\cA(M_1,\dots,M_m)$ using the algorithm \texttt{Transfer} and then runs the algorithm \texttt{UnifStable} would decide, by Theorem~\ref{thm:main}(i), whether all products of $M_1,\dots,M_m$ are bounded. In the same way, by Theorem~\ref{thm:main}(ii), an algorithm deciding whether $\lambda(\cA(M_1, \ldots, M_m))\le0$ would give an algorithm deciding whether $\varrho(M_1,\dots,M_m)\le1$. Since these discrete-time problems are undecidable by Theorem~\ref{thm:discrete}, we obtain the following.

\begin{corollary}\label{cor:undec}
\begin{enumerate}[label=(\roman*),leftmargin=*]
\item For every fixed $n \geq 94$ and $m \geq 3$, it is undecidable whether a switched linear system~\eqref{eq:switched} on $\RR^{n}$ with $m$ subsystems, determined by matrices with rational entries, is uniformly stable. The same holds for systems whose subsystems are all determined by matrices with nonnegative off-diagonal entries.
\item For every fixed $m \geq 3$, it is undecidable whether or not a switched linear system~\eqref{eq:switched} with $m$ subsystems, determined by matrices $A_1, \ldots, A_m$ with rational entries, satisfies $\lambda(A_1, \ldots, A_m)\le0$ (here, the dimension $n$ of the system is part of the input to the algorithm). The same holds for systems whose subsystems are all determined by matrices with nonnegative off-diagonal entries.
\end{enumerate}
\end{corollary}
\begin{proof}
(i) Let $M_1,M_2$ be arbitrary $47\times47$ matrices with nonnegative rational entries. Then $\cA(M_1,M_2)$ is a switched linear system on $\R^{94}$ with three subsystems, determined by the rational matrices $T_1,T_2,S$, whose off-diagonal entries are nonnegative (Section~\ref{sec:construction}). By Theorem~\ref{thm:main}(i), the switched system $\cA(M_1,M_2)$ is uniformly stable if and only if all products of $M_1,M_2$ are bounded, and by Theorem~\ref{thm:discrete}(a) this latter property is undecidable. Thus there is no algorithm which decides uniform stability of the collection of switched linear systems of the form $\cA(M_1,M_2)$. Hence, no such algorithm can exist for the broader class of all switched linear systems described by matrices $A_1, A_2, A_3 \in \QQ^{94 \times 94}$ with nonnegative off-diagonal entries, nor for all switched linear systems described by arbitrary matrices $A_1, A_2, A_3 \in \QQ^{94 \times 94}$.

To get the undecidability result for $n>94$, the necessary modification of the above argument is to replace each matrix $A\in\{T_1,T_2,S\}$ by $\operatorname{diag}(A,-I_{n-94})$. The state transition matrices then become $\operatorname{diag}(\Phi_\sigma(t),e^{-t}I_{n-94})$, which preserves uniform stability and keeps the off-diagonal entries nonnegative. For $m>3$, the fix is to add copies of the subsystem $\dot x=Sx$ (this does not change the set of state transition matrices).

(ii) The argument is the same as for (i) but with Theorem~\ref{thm:main}(ii) and Theorem~\ref{thm:discrete}(b) in place of Theorem~\ref{thm:main}(i) and Theorem~\ref{thm:discrete}(a), and adding copies of the subsystem $\dot x=Sx$ when $m>3$. The only difference is that Theorem~\ref{thm:discrete}(b) concerns matrices $M_1,M_2$ of arbitrary size $n$ (in \cite{BT00}, this size depends on the instance of the undecidable problem from which $M_1,M_2$ are constructed), so the systems $\cA(M_1,M_2)$ have varying dimension $2n$; this is why, unlike in (i), the dimension is part of the input in (ii).
\end{proof}

\begin{remark}
The switched system~\eqref{eq:switched} is said to be \textit{exponentially stable} if $\lambda(A_1,\dots,A_m)<0$ and \textit{exponentially unstable} if $\lambda(A_1,\dots,A_m)>0$ \cite[Definition~2.17]{SG11}. By Theorem~\ref{thm:main}(ii), for any real matrices $M_1, \ldots, M_m$ the system $\cA(M_1,\dots,M_m)$ is never exponentially stable, and it is exponentially unstable if and only if $\varrho(M_1,\dots,M_m)>1$. Thus, Corollary~\ref{cor:undec}(ii) immediately implies that exponential instability of continuous-time switched linear systems is also undecidable.
\end{remark}

%======================================================================
\section{Discussion and open problems}\label{sec:discussion}
%======================================================================

A very natural question is whether the above work can also be used to show that UAS is undecidable. Unfortunately, this is not the case. By Theorem~\ref{thm:main}(ii), the systems $\cA(M_1,\dots,M_m)$ are never UAS, no matter which matrices $M_1,\dots,M_m$ we start with. Indeed, while the subsystem $\dot x=T_1x$ is active, every state of the form $(0,y)$ stays where it is, so not all solutions converge to zero.

One might hope to repair this by subtracting a small multiple $\varepsilon I$ of the identity matrix from each of the matrices $T_1,\dots,T_m,S$. This multiplies every state transition matrix $\Phi_\sigma(t)$ by $e^{-\varepsilon t}$, and therefore lowers the largest Lyapunov exponent by exactly $\varepsilon$. If $\varrho(M_1,\dots,M_m)\le1$, the ``shifted system'' is then UAS by Theorem~\ref{thm:main}(ii) and Lemma~\ref{lem:uas}, while if $\varrho(M_1,\dots,M_m)>1$, the shifted system is not UAS as long as $\varepsilon \leq \lambda(\cA(M_1,\dots,M_m))$. To obtain undecidability of UAS in this way, we would therefore need an algorithm which computes from $M_1,\dots,M_m$ a rational number $\varepsilon>0$ that is at most $\lambda(\cA(M_1,\dots,M_m))$ whenever $\varrho(M_1,\dots,M_m)>1$. However, no such algorithm exists. The reason is that both UAS and the inequality $\varrho(M_1,\dots,M_m)>1$ can be verified in finitely many steps whenever they hold: for UAS, by an algorithm which searches for a Lyapunov function of a suitable form \cite[Theorem~7.30 and Lemma~4.26]{BM15}, and for $\varrho(M_1,\dots,M_m)>1$, by an algorithm which searches for a product $M_v$ with $\rho(M_v)>1$ (Theorem~\ref{thm:BW} and \cite{Tar51}). If $\varepsilon$ could be computed as above, then running these two searches ``side by side'' (the first one being on the shifted system) would decide whether $\varrho(M_1,\dots,M_m)\le1$, contradicting Theorem~\ref{thm:discrete}(b). In other words, although $\lambda(\cA(M_1,\dots,M_m))$ is positive whenever $\varrho(M_1,\dots,M_m)>1$, no algorithm can compute a positive lower bound for it from $M_1,\dots,M_m$.

The question of whether UAS of continuous-time switched linear systems is decidable, which is the continuous-time counterpart of the open problem for discrete-time systems mentioned in the introduction \cite[Problem~10.2]{BTT04}, thus requires a different approach. The authors speculate that one such approach may be to make use of the recent proof that global asymptotic stability of homogeneous polynomial vector fields is undecidable \cite{SLL}, by somehow passing from this new undecidability result to UAS of continuous-time switched systems. More work is required to investigate this approach.

Our work also leaves open the question of the smallest dimension in which uniform stability is undecidable. Our lowest dimension of $n=94$ comes from the construction in \cite{BC03} together with the procedure of Section \ref{sec:construction} (which doubles the dimension when passing from the discrete-time system to the continuous-time one), and it is unknown if either of these is minimal with respect to dimension.

\section*{Use of Generative AI}
Claude (Anthropic) was used to draft the construction and proofs of the main results, following the authors' suggestion that, since several new undecidability results (including \cite{SLL}) have recently been proven, reductions to continuous-time switched systems may be possible. After some work, we ended up with a much simpler construction than the one originally proposed, which relies only on classical undecidability results related to matrix products and the joint spectral radius. Claude was also used to draft much of the text and to search the literature. The authors have verified the references, checked all of the proofs in detail (and revised all of them for clarity), substantially edited the exposition, and take full responsibility for the content of this paper.

\bibliographystyle{ACM-Reference-Format}
\bibliography{refs}


\begin{thebibliography}{21}

%%% the Web address.

\ifx \showCODEN    \undefined \def \showCODEN     #1{\unskip}     \fi
\ifx \showISBNx    \undefined \def \showISBNx     #1{\unskip}     \fi
\ifx \showISBNxiii \undefined \def \showISBNxiii  #1{\unskip}     \fi
\ifx \showISSN     \undefined \def \showISSN      #1{\unskip}     \fi
\ifx \showLCCN     \undefined \def \showLCCN      #1{\unskip}     \fi
\ifx \shownote     \undefined \def \shownote      #1{#1}          \fi
\ifx \showarticletitle \undefined \def \showarticletitle #1{#1}   \fi
\ifx \showURL      \undefined \def \showURL       {\relax}        \fi
% invisible to TeX
\providecommand\bibfield[2]{#2}
\providecommand\bibinfo[2]{#2}
\providecommand\natexlab[1]{#1}
\providecommand\showeprint[2][]{arXiv:#2}

\bibitem[Balde et~al\mbox{.}(2009)]%
        {BBM09}
\bibfield{author}{\bibinfo{person}{Moussa Balde}, \bibinfo{person}{Ugo
  Boscain}, {and} \bibinfo{person}{Paolo Mason}.}
  \bibinfo{year}{2009}\natexlab{}.
\newblock \showarticletitle{A note on stability conditions for planar switched
  systems}.
\newblock \bibinfo{journal}{\emph{Internat. J. Control}} \bibinfo{volume}{82},
  \bibinfo{number}{10} (\bibinfo{year}{2009}), \bibinfo{pages}{1882--1888}.
\newblock


\bibitem[Berger and Wang(1992)]%
        {BW92}
\bibfield{author}{\bibinfo{person}{Marc~A. Berger} {and} \bibinfo{person}{Yang
  Wang}.} \bibinfo{year}{1992}\natexlab{}.
\newblock \showarticletitle{Bounded semigroups of matrices}.
\newblock \bibinfo{journal}{\emph{Linear Algebra Appl.}}  \bibinfo{volume}{166}
  (\bibinfo{year}{1992}), \bibinfo{pages}{21--27}.
\newblock


\bibitem[Blanchini(1995)]%
        {Bla95}
\bibfield{author}{\bibinfo{person}{Franco Blanchini}.}
  \bibinfo{year}{1995}\natexlab{}.
\newblock \showarticletitle{Nonquadratic {L}yapunov functions for robust
  control}.
\newblock \bibinfo{journal}{\emph{Automatica}} \bibinfo{volume}{31},
  \bibinfo{number}{3} (\bibinfo{year}{1995}), \bibinfo{pages}{451--461}.
\newblock


\bibitem[Blanchini and Miani(2015)]%
        {BM15}
\bibfield{author}{\bibinfo{person}{Franco Blanchini} {and}
  \bibinfo{person}{Stefano Miani}.} \bibinfo{year}{2015}\natexlab{}.
\newblock \bibinfo{booktitle}{\emph{Set-Theoretic Methods in Control}
  (\bibinfo{edition}{second} ed.)}.
\newblock \bibinfo{publisher}{Birkh{\"a}user}, \bibinfo{address}{Cham}.
\newblock


\bibitem[Blondel et~al\mbox{.}(2001)]%
        {BBKT01}
\bibfield{author}{\bibinfo{person}{Vincent~D. Blondel},
  \bibinfo{person}{Olivier Bournez}, \bibinfo{person}{Pascal Koiran}, {and}
  \bibinfo{person}{John~N. Tsitsiklis}.} \bibinfo{year}{2001}\natexlab{}.
\newblock \showarticletitle{The stability of saturated linear dynamical systems
  is undecidable}.
\newblock \bibinfo{journal}{\emph{J. Comput. System Sci.}}
  \bibinfo{volume}{62}, \bibinfo{number}{3} (\bibinfo{year}{2001}),
  \bibinfo{pages}{442--462}.
\newblock


\bibitem[Blondel and Canterini(2003)]%
        {BC03}
\bibfield{author}{\bibinfo{person}{Vincent~D. Blondel} {and}
  \bibinfo{person}{Vincent Canterini}.} \bibinfo{year}{2003}\natexlab{}.
\newblock \showarticletitle{Undecidable problems for probabilistic automata of
  fixed dimension}.
\newblock \bibinfo{journal}{\emph{Theory of Computing Systems}}
  \bibinfo{volume}{36}, \bibinfo{number}{3} (\bibinfo{year}{2003}),
  \bibinfo{pages}{231--245}.
\newblock


\bibitem[Blondel et~al\mbox{.}(2004)]%
        {BTT04}
\bibfield{author}{\bibinfo{person}{Vincent~D. Blondel},
  \bibinfo{person}{Jacques Theys}, {and} \bibinfo{person}{John~N. Tsitsiklis}.}
  \bibinfo{year}{2004}\natexlab{}.
\newblock \showarticletitle{When is a pair of matrices stable?}
\newblock In \bibinfo{booktitle}{\emph{Unsolved Problems in Mathematical
  Systems and Control Theory}}, \bibfield{editor}{\bibinfo{person}{Vincent~D.
  Blondel} {and} \bibinfo{person}{Alexandre Megretski}} (Eds.).
  \bibinfo{publisher}{Princeton University Press}, \bibinfo{address}{Princeton,
  NJ}, \bibinfo{pages}{304--308}.
\newblock
\newblock
\shownote{Problem~10.2}.


\bibitem[Blondel and Tsitsiklis(2000a)]%
        {BT00}
\bibfield{author}{\bibinfo{person}{Vincent~D. Blondel} {and}
  \bibinfo{person}{John~N. Tsitsiklis}.} \bibinfo{year}{2000}\natexlab{a}.
\newblock \showarticletitle{The boundedness of all products of a pair of
  matrices is undecidable}.
\newblock \bibinfo{journal}{\emph{Systems \& Control Letters}}
  \bibinfo{volume}{41}, \bibinfo{number}{2} (\bibinfo{year}{2000}),
  \bibinfo{pages}{135--140}.
\newblock


\bibitem[Blondel and Tsitsiklis(2000b)]%
        {BTsurvey}
\bibfield{author}{\bibinfo{person}{Vincent~D. Blondel} {and}
  \bibinfo{person}{John~N. Tsitsiklis}.} \bibinfo{year}{2000}\natexlab{b}.
\newblock \showarticletitle{A survey of computational complexity results in
  systems and control}.
\newblock \bibinfo{journal}{\emph{Automatica}} \bibinfo{volume}{36},
  \bibinfo{number}{9} (\bibinfo{year}{2000}), \bibinfo{pages}{1249--1274}.
\newblock


\bibitem[Boscain(2002)]%
        {Bos02}
\bibfield{author}{\bibinfo{person}{Ugo Boscain}.}
  \bibinfo{year}{2002}\natexlab{}.
\newblock \showarticletitle{Stability of planar switched systems: the linear
  single input case}.
\newblock \bibinfo{journal}{\emph{SIAM Journal on Control and Optimization}}
  \bibinfo{volume}{41}, \bibinfo{number}{1} (\bibinfo{year}{2002}),
  \bibinfo{pages}{89--112}.
\newblock


\bibitem[Chitour et~al\mbox{.}(2021)]%
        {CGPS21}
\bibfield{author}{\bibinfo{person}{Yacine Chitour}, \bibinfo{person}{Nicola
  Guglielmi}, \bibinfo{person}{Vladimir~Yu. Protasov}, {and}
  \bibinfo{person}{Mario Sigalotti}.} \bibinfo{year}{2021}\natexlab{}.
\newblock \showarticletitle{Switching systems with dwell time: computing the
  maximal {L}yapunov exponent}.
\newblock \bibinfo{journal}{\emph{Nonlinear Analysis: Hybrid Systems}}
  \bibinfo{volume}{40} (\bibinfo{year}{2021}), \bibinfo{pages}{101021}.
\newblock


\bibitem[Gurvits and Olshevsky(2009)]%
        {GO09}
\bibfield{author}{\bibinfo{person}{Leonid Gurvits} {and}
  \bibinfo{person}{Alexander Olshevsky}.} \bibinfo{year}{2009}\natexlab{}.
\newblock \showarticletitle{On the {NP}-hardness of checking matrix polytope
  stability and continuous-time switching stability}.
\newblock \bibinfo{journal}{\emph{IEEE Trans. Automat. Control}}
  \bibinfo{volume}{54}, \bibinfo{number}{2} (\bibinfo{year}{2009}),
  \bibinfo{pages}{337--341}.
\newblock


\bibitem[Horn and Johnson(2013)]%
        {HJ13}
\bibfield{author}{\bibinfo{person}{Roger~A. Horn} {and}
  \bibinfo{person}{Charles~R. Johnson}.} \bibinfo{year}{2013}\natexlab{}.
\newblock \bibinfo{booktitle}{\emph{Matrix Analysis} (\bibinfo{edition}{second}
  ed.)}.
\newblock \bibinfo{publisher}{Cambridge University Press},
  \bibinfo{address}{Cambridge}.
\newblock


\bibitem[Jungers(2009)]%
        {Jun09}
\bibfield{author}{\bibinfo{person}{Rapha{\"e}l Jungers}.}
  \bibinfo{year}{2009}\natexlab{}.
\newblock \bibinfo{booktitle}{\emph{The Joint Spectral Radius: Theory and
  Applications}}. \bibinfo{series}{Lecture Notes in Control and Information
  Sciences}, Vol.~\bibinfo{volume}{385}.
\newblock \bibinfo{publisher}{Springer}, \bibinfo{address}{Berlin}.
\newblock


\bibitem[Liberzon(2003)]%
        {Lib03}
\bibfield{author}{\bibinfo{person}{Daniel Liberzon}.}
  \bibinfo{year}{2003}\natexlab{}.
\newblock \bibinfo{booktitle}{\emph{Switching in Systems and Control}}.
\newblock \bibinfo{publisher}{Birkh{\"a}user}, \bibinfo{address}{Boston}.
\newblock


\bibitem[Prabhakar and Viswanathan(2013)]%
        {PV13}
\bibfield{author}{\bibinfo{person}{Pavithra Prabhakar} {and}
  \bibinfo{person}{Mahesh Viswanathan}.} \bibinfo{year}{2013}\natexlab{}.
\newblock \showarticletitle{On the decidability of stability of hybrid
  systems}. In \bibinfo{booktitle}{\emph{Proceedings of the 16th International
  Conference on Hybrid Systems: Computation and Control (HSCC~'13)}}.
  \bibinfo{publisher}{ACM}, \bibinfo{address}{New York, NY},
  \bibinfo{pages}{53--62}.
\newblock


\bibitem[Protasov and Jungers(2016)]%
        {PJ16}
\bibfield{author}{\bibinfo{person}{Vladimir~Yu. Protasov} {and}
  \bibinfo{person}{Rapha{\"e}l~M. Jungers}.} \bibinfo{year}{2016}\natexlab{}.
\newblock \showarticletitle{Analysing the stability of linear systems via
  exponential {C}hebyshev polynomials}.
\newblock \bibinfo{journal}{\emph{IEEE Trans. Automat. Control}}
  \bibinfo{volume}{61}, \bibinfo{number}{3} (\bibinfo{year}{2016}),
  \bibinfo{pages}{795--798}.
\newblock


\bibitem[Rota and Strang(1960)]%
        {RS60}
\bibfield{author}{\bibinfo{person}{Gian-Carlo Rota} {and}
  \bibinfo{person}{Gilbert Strang}.} \bibinfo{year}{1960}\natexlab{}.
\newblock \showarticletitle{A note on the joint spectral radius}.
\newblock \bibinfo{journal}{\emph{Indagationes Mathematicae}}
  \bibinfo{volume}{22} (\bibinfo{year}{1960}), \bibinfo{pages}{379--381}.
\newblock


\bibitem[Shevchenko et~al\mbox{.}(2026)]%
        {SLL}
\bibfield{author}{\bibinfo{person}{Ivan~O. Shevchenko}, \bibinfo{person}{Jun
  Liu}, {and} \bibinfo{person}{Xinzhi Liu}.} \bibinfo{year}{2026}\natexlab{}.
\newblock \bibinfo{title}{Global asymptotic stability of homogeneous polynomial
  vector fields is undecidable}.
\newblock \bibinfo{howpublished}{arXiv:2610.12434v2}.
\newblock


\bibitem[Sun and Ge(2011)]%
        {SG11}
\bibfield{author}{\bibinfo{person}{Zhendong Sun} {and}
  \bibinfo{person}{Shuzhi~Sam Ge}.} \bibinfo{year}{2011}\natexlab{}.
\newblock \bibinfo{booktitle}{\emph{Stability Theory of Switched Dynamical
  Systems}}.
\newblock \bibinfo{publisher}{Springer}, \bibinfo{address}{London}.
\newblock


\bibitem[Tarski(1951)]%
        {Tar51}
\bibfield{author}{\bibinfo{person}{Alfred Tarski}.}
  \bibinfo{year}{1951}\natexlab{}.
\newblock \bibinfo{booktitle}{\emph{A Decision Method for Elementary Algebra
  and Geometry} (\bibinfo{edition}{second} ed.)}.
\newblock \bibinfo{publisher}{University of California Press},
  \bibinfo{address}{Berkeley and Los Angeles}.
\newblock


\end{thebibliography}

\end{document}